\documentclass[a4paper,12pt]{amsart}

\usepackage[colorlinks=true,linkcolor=magenta,citecolor=cyan,urlcolor=olive]{hyperref}
\usepackage{amsmath,amssymb,amsxtra,cleveref,float,paralist,mathrsfs,tikz,upgreek,xcolor}
\usepackage[top=2cm,bottom=2cm,left=3cm,right=3cm]{geometry}
\usetikzlibrary{arrows.meta}

\newtheorem{theorem}{Theorem}
\newtheorem{hypothesis}[theorem]{Hypothesis}
\newtheorem{proposition}[theorem]{Proposition}
\newtheorem{lemma}[theorem]{Lemma}

\newcommand{\fm}{\mathfrak m}
\newcommand{\bH}{\mathbb H}
\renewcommand{\sinh}{\operatorname{sh}}
\renewcommand{\cosh}{\operatorname{ch}}
\newcommand{\bS}{\mathbb S}
\newcommand{\Avg}{\operatorname{Avg}}
\renewcommand{\d}{\mathrm d}
\newcommand{\cX}{\mathcal X}
\newcommand{\0}{\mathbf 0}
\newcommand{\fM}{\mathfrak M}
\newcommand{\supp}{\operatorname{supp}}
\newcommand{\bC}{\mathbb C}
\newcommand{\bZ}{\mathbb Z}
\newcommand{\sgn}{\operatorname{sgn}}
\newcommand{\e}{\mathrm e}
\renewcommand{\i}{\mathrm i}
\newcommand{\bR}{\mathbb R}
\newcommand{\Real}{\operatorname{Re}}

\newcommand{\cU}{\mathcal U}
\newcommand{\cV}{\mathcal V}
\newcommand{\cR}{\mathcal R}
\newcommand{\tcR}{\widetilde{\mathcal R}}
\newcommand{\ta}{\widetilde a}
\newcommand{\bI}{\mathbf I}
\newcommand{\tbI}{\widetilde{\mathbf I}}
\newcommand{\bJ}{\mathbf J}
\newcommand{\bK}{\mathbf K}
\newcommand{\bL}{\mathbf L}
\newcommand{\cM}{\mathcal M}
\newcommand{\tX}{\widetilde X}
\newcommand{\Id}{\mathrm{Id}}
\newcommand{\tbeta}{\widetilde\beta}
\newcommand{\1}{\mathbf 1}

\numberwithin{equation}{section}

\allowdisplaybreaks

\title[Spherical maximal operators on hyperbolic spaces]{The threshold for $L^p$-boundedness of spherical maximal operators on hyperbolic spaces}
\author{Yunxiang Wang}
\address{Yunxiang Wang, Department of Mathematics, Sun Yat-sen University, Guangzhou, 510275, P. R. China}
\email{\href{mailto: wangyx677@mail.sysu.edu.cn}{wangyx677@mail.sysu.edu.cn}}
\date{\today}

\begin{document}

\begin{abstract}
    Let $\mathfrak m^\alpha$ be the spherical maximal operator of real order $\alpha$ on the $n$-dimensional hyperbolic space $\mathbb H^n$. In this article we show that, assuming the Euclidean local smoothing estimate at $p=2n/(n-1)$ with an arbitrarily small Sobolev loss, $\mathfrak m^\alpha$ is bounded on $L^p(\mathbb H^n)$ whenever $2<p<\infty$ and
    \begin{align*}
        \alpha>A_n(p):=\max\!\left\{\frac1p-\frac{n-1}2,-\frac{n-1}p\right\}.
    \end{align*}
    This sufficient condition agrees with the necessary condition of Chen et al. [J. Geom. Anal. 35 (2025)] except at equality. Thus, under the stated local smoothing hypothesis, $L^p$-boundedness of $\mathfrak m^\alpha$ has the sharp threshold $A_n(p)$.
\end{abstract}

\maketitle

\section{Introduction}

Let $\bH^n$ be the $n$-dimensional hyperbolic space with $n\geq 2$. For real $\alpha>(1-n)/2$, El Kohen \cite{ElK80spherical} introduced the spherical means $M^\alpha_t$ of order $\alpha$ on $\bH^n$ and the associated maximal operators
\begin{align*}
    \fm^\alpha(f)(x):=\sup_{t>0}|M^\alpha_t(f)(x)|.
\end{align*}
When $\alpha>0$, these means are given by
\begin{align}\label{eq:S1defsphmea}
    M^\alpha_t(f)(x)=\frac{(\sinh t)^{2-n}}{\Gamma(\alpha)\,(\cosh t-1)^\alpha}\int_{B(x,t)}\big(\cosh t-\cosh d(x,y)\big)^{\alpha-1}f(y)\,\d V(y),
\end{align}
where $d(\cdot,\cdot)$ is the geodesic distance, $B(x,t)$ is the geodesic ball of radius $t$ centered at $x$ and $\d V$ is the Riemannian measure on $\bH^n$. At $\alpha=0$,
\begin{align*}
    M^0_t(f)(x)=|\bS^{n-1}|\Avg_{S(x,t)}f,
\end{align*}
where $S(x,t)=\partial B(x,t)$ and $\Avg_{S(x,t)}$ denotes the normalized surface average over this sphere.

El Kohen \cite[Theorem~3, 1)]{ElK80spherical} and Chen et al. \cite[Theorem~1.2]{CSWY25spherical} showed that for $\alpha\in\bR$ and $1<p<\infty$, $\fm^\alpha$ is bounded on $L^p(\bH^n)$ provided that
\begin{align*}
    \alpha>\begin{cases}
        1-n+\frac np, & 1<p\leq2,\smallskip\\
        \max\!\left\{\tfrac{2-n}p-\tfrac1{pP_n},\tfrac{2-n}p-\tfrac{p-2}{pP_n(P_n-2)}\right\}, & 2<p<\infty,
    \end{cases}
\end{align*}
where $P_2=4$ and $P_n=2(n+1)/(n-1)$ for $n\geq 3$. Chen et al. \cite[Theorem~1.1]{CSWY25spherical} also proved that the necessary condition for $L^p$-boundedness requires
\begin{align*}
    \begin{cases}
        \alpha>1-n+\tfrac np, & 1<p\leq2,\smallskip\\
        \alpha\geq A_n(p), & 2<p<\infty,
    \end{cases}
\end{align*}
where
\begin{align}\label{eq:S1defAnp}
    A_n(p):=\max\!\left\{\frac1p-\frac{n-1}2,-\frac{n-1}p\right\}.
\end{align}
For $1<p\leq 2$, these conditions give the exact range of $\alpha$. For $2<p<\infty$, there is a gap between the sufficient condition and the lower bound $A_n(p)$.

For radial functions, the author \cite{Wan26spherical} showed that for $\alpha\in\bR$, $\fm^\alpha$ is bounded on $L^p_{\mathrm{rad}}(\bH^n)$ if and only if
\begin{align*}
    \begin{cases}
        \alpha>1-n+\frac np, & 1<p\leq 2\\
        \alpha>A_n(p), & 2<p\leq q_n\\
        \alpha\geq A_n(p), & q_n<p<\infty
    \end{cases}
\end{align*}
with
\begin{align*}q_n=\frac{2n}{(n-1)},
\end{align*}
and conjectured that $A_n(p)$ is also the threshold for boundedness on the full space $L^p(\bH^n)$ when $2<p<\infty$.

In this article we prove that, assuming the following local smoothing hypothesis for the Euclidean wave equation, $\fm^\alpha$ is bounded on $L^p(\bH^n)$ whenever $\alpha$ is strictly above the conjectured threshold $A_n(p)$ and $2<p<\infty$.
\begin{hypothesis}\label{hypo:EuLS}
    For every $\varepsilon>0$ and $g\in C^\infty_c(\bR^n)$,
    \begin{align*}
        \left(\int_1^2\left\|\e^{\i t\sqrt{-\Delta_{\bR^n}}}(g)\right\|^{q_n}_{L^{q_n}(\bR^n)}\d t\right)^{1/q_n}\lesssim_\varepsilon \|g\|_{W^{q_n}_\varepsilon(\bR^n)}.
    \end{align*}
    Here $\|\varphi\|_{W^p_\alpha(\bR^n)}$ denotes the classical inhomogeneous $L^p$ Sobolev norm of $\varphi$ on $\bR^n$ given by $\|(\Id-\Delta_{\bR^n})^{\alpha/2}(\varphi)\|_{L^p(\bR^n)}$.
\end{hypothesis}

Our main result is the following theorem.
\begin{theorem}\label{thm:main}
    Suppose Hypothesis~\ref{hypo:EuLS} holds. Let $2<p<\infty$. If $\alpha>A_n(p)$, then
    \begin{align*}
        \|\fm^\alpha(f)\|_{L^p(\bH^n)}\lesssim_{n,p,\alpha}\|f\|_{L^p(\bH^n)}.
    \end{align*}
\end{theorem}
The relations between $\alpha$ and $p$ in Theorem~\ref{thm:main} are indicated in Figure~\ref{fig:1} below.
\begin{figure}[H]
    \centering
    \begin{tikzpicture}[scale=10,>=Stealth]
        \fill[black!10] (0,0)--(.25,-.25)--(.5,0)--(.5,.15)--(0,.15)--cycle;
        \filldraw[fill=white,draw=black,thick] (.25,-.25) circle (0.5pt);
        \filldraw[fill=white,draw=black,thick] (0,0) circle (0.5pt);
        \filldraw[fill=white,draw=black,thick] (.5,0) circle (0.5pt);
        \draw[->] (-.1,0)--(.6,0) node[right] {$1/p$};
        \draw[->] (0,-.3)--(0,.2) node[above] {$\alpha$};
        \draw[black,very thick,dashed] (0,0)--(.25,-.25) node[below right] {$A$}--(.5,0) node[above left] {$B$};
        \draw (.25,-.01)--(.25,0.01) node[above right] {$\frac14$};
        \draw (.5,.01)--(.5,-0.01) node[below] {$\frac12$};
        \draw (-0.01,-.25)--(.01,-.25) node[left] {$-\frac14$};
        \node[below left] at (0,0) {$O$};
        \draw[dashed] (0,-.25)--(.25,-.25)--(.25,0);
        \draw[dashed] (.5,0)--(.5,.2);
    \end{tikzpicture}
    \caption{The $(1/p,\alpha)$-plot for $n=2$. $\fm^\alpha$ is bounded on $L^p(\bH^2)$ for $2<p<\infty$ if $(1/p,\alpha)$ is  strictly above the dashed folded segments $OAB$.}
    \label{fig:1}
\end{figure}
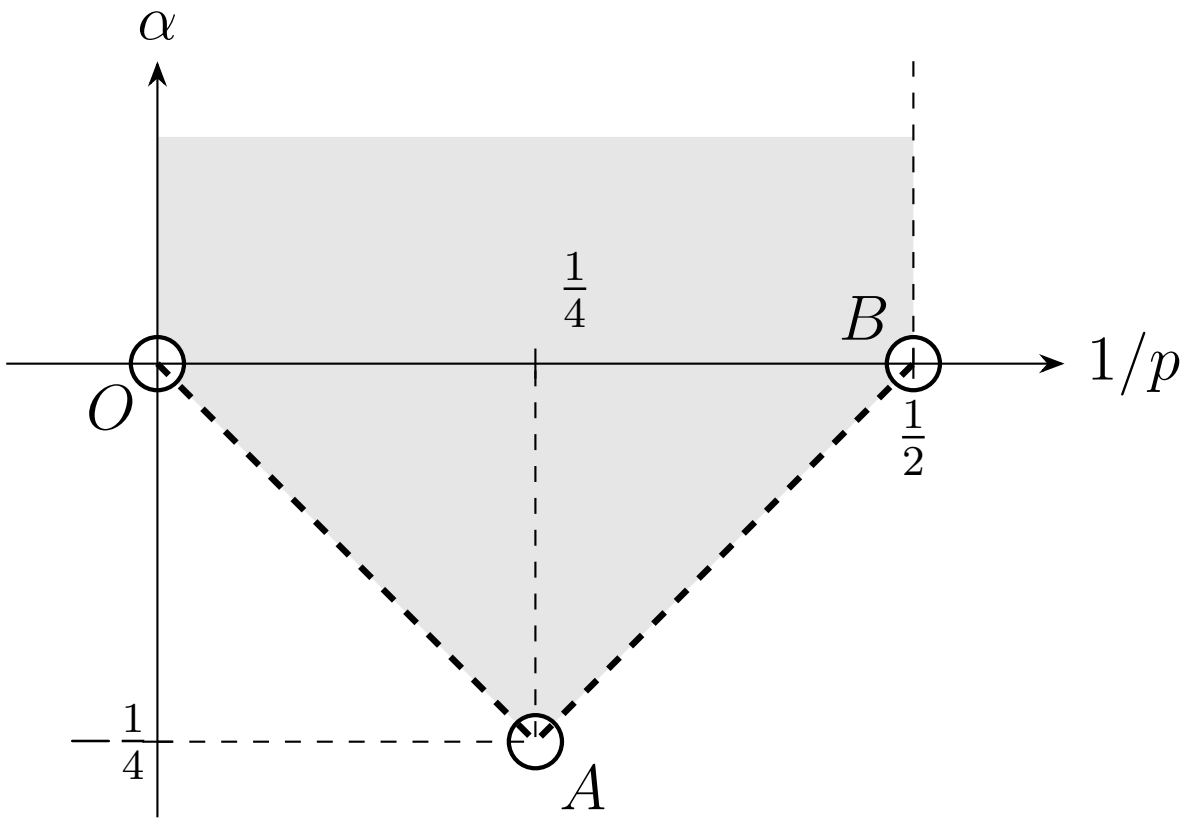

The Euclidean spherical maximal operators $\fM^\alpha$ of order $\alpha$ were introduced by Stein \cite{Ste76spherical}. Sogge \cite[Sections~6.3 and~8.3]{Sog17book} discussed how local smoothing estimates for Fourier integral operators yield $L^p$-boundedness of spherical maximal operators. In particular, applying the cirterion of Liu et al. \cite[Proposition~4.1]{LSSY24spherical} shows that Hypothesis~\ref{hypo:EuLS} and interpolation imply $L^p$-boundedness of $\fM^\alpha$ whenever $\alpha>A_n(p)$ and $2<p<\infty$. Liu et al. \cite[Theorem~1.1]{LSSY24spherical} also showed that $\alpha\geq A_n(p)$ is necessary for Euclidean $L^p$-boundedness when $2<p<\infty$. Thus, for $2<p<\infty$, Theorem~\ref{thm:main} matches the Euclidean threshold, showing that the geometry at infinity of $\bH^n$ imposes no additional restriction on the critical order for $L^p$-boundedness of spherical maximal operators.
\smallskip

For $2<p\leq q_n$, the radial result \cite[Theorem~1.1]{Wan26spherical} shows that the strict inequality $\alpha>A_n(p)$ is also necessary. For $q_n<p<\infty$, Theorem~\ref{thm:main} leaves only the case $\alpha=A_n(p)$ open. Additionally, in dimension $2$, the conclusion is unconditional because Guth, Wang and Zhang \cite{GWZ20localsmoothing} proved the required local smoothing estimate. In every dimension $n\geq 2$, Hypothesis~\ref{hypo:EuLS} is the Euclidean local smoothing estimate stated in \cite[Theorem~1.1]{Ope26localsmoothing} evaluated at $p=q_n$.
\smallskip

The two affine functions of $1/p$ in the definition \eqref{eq:S1defAnp} of $A_n(p)$ agree at $p=q_n$, where
\begin{align*}
    A_n(q_n)=-\frac{(n-1)^2}{2n}.
\end{align*}
It therefore suffices to prove the estimate at $p=q_n$ and interpolate with the known $L^2$- and $L^\infty$-boundedness in \cite[Theorem~3, 2)]{ElK80spherical}. In Section~\ref{sec:3} we use the upper half-space model to deal with the maximal operators over $0<t\leq 10$. In Section~\ref{sec:4}, we treat the maximal operators over unit intervals at large radii by decomposing the kernels of the spherical means $M^\alpha_t$ according to the relative heights of $x$ and $y$ and applying the quadratic-phase estimate of \cite[Section~4]{WY26localsmoothing}. Finally in Section~\ref{sec:5} we complete the proof of Theorem~\ref{thm:main} by interpolation.

\section{Preliminaries}\label{sec:2}

In this section we recall basic facts about the upper half-space model of $\bH^n$ and the spherical means.

\subsection{The upper half-space model}

Let $\bR^{n-1}\rtimes \bR_+$ be the upper half-space model of $\bH^n$. For two points $x=(v,X)$ and $y=(w,Y)$ in $\bH^n$, the hyperbolic distance $d(x,y)$ and the Riemannian measure $\d V$ are respectively given by
\begin{align*}
    \cosh d(x,y)=\frac{|v-w|^2+X^2+Y^2}{2XY}\qquad\text{and}\qquad\d V(x)=X^{-n}\d v\d X.
\end{align*}
Left translations under the group law
\begin{align*}
    x\cdot y=(v+Xw,XY)
\end{align*}
preserve both distance and measure. The identity element under this group law is $\0=(0,1)$.

\subsection{Spherical means on \texorpdfstring{$\bH^n$}{Hn}}

Let
\begin{align*}
    D_\alpha(u):=\frac{u_+^{\alpha-1}}{\Gamma(\alpha)}
\end{align*}
be the distribution defined a priori for $\Real\alpha>0$. The identity
\begin{align*}
    \frac\d{\d u}D_\alpha(u)=D_{\alpha-1}(u)
\end{align*}
extends $D_\alpha$ analytically to an entire family of distributions. Following \cite{ElK80spherical}, we write the spherical means $M^\alpha_t$ as
\begin{align}\label{eq:S2defhypsphmea}
    M^\alpha_t(f)(x)=\int_{\bH^n}K^\alpha_t(d(x,y))\,f(y)\,\d V(y),
\end{align}
where
\begin{align}\label{eq:S2defker}
    K^\alpha_t(r):=\frac{2^\alpha\e^{\alpha t}(\sinh t)^{2-n}}{(\e^t-1)^{2\alpha}}\,D_\alpha(\cosh t-\cosh r).
\end{align}
In particular, when $\Real\alpha>0$, $M^\alpha_t$ takes the form \eqref{eq:S1defsphmea}. Note that for all $\alpha\in\bC$ and $t>0$,
\begin{align}\label{eq:S2suppker}
    \supp K^\alpha_t\subset [0,t].
\end{align}

\subsection{A Sobolev inequality for the time supremum}

We use the following lemma to pass from time-space estimates to maximal estimates.
\begin{lemma}\label{lem:S2Sobine}
    Let $I$ be an interval of length $|I|$ and let $1<p<\infty$. Suppose $F_t(x)$ is a function on a measure space $(\cX,\d\mu)$ that is differentiable in $t\in I$. Then we have
    \begin{align*}
        \left\|\sup_{t\in I}|F_t|\right\|_{L^p(\cX,\d\mu)}&\lesssim |I|^{-\frac1p}\left(\int_I\|F_t\|^p_{L^p(\cX,\d\mu)}\d t\right)^{\frac1p}\\
        &\qquad+\left(\int_I\|F_t\|^p_{L^p(\cX,\d\mu)}\d t\right)^{\frac1p\left(1-\frac1p\right)}\left(\int_I\|\partial_tF_t\|^p_{L^p(\cX,\d \mu)}\d t\right)^{\frac1{p^2}}.
    \end{align*}
\end{lemma}
\begin{proof}
    See the proof of \cite[Lemma~2.4.2]{Sog17book}.
\end{proof}

\section{Estimates for bounded radii}\label{sec:3}

In this section, we are going to show the following bound concerning the local part of $\fm^\alpha$.
\begin{theorem}\label{thm:S3main}
    Suppose Hypothesis~\ref{hypo:EuLS} holds. If $\Real\alpha>A_n(q_n)$, then
    \begin{align*}
        \left\|\sup_{0<t\leq 10}|M^\alpha_t(f)|\right\|_{L^{q_n}(\bH^n)}\lesssim_\alpha \|f\|_{L^{q_n}(\bH^n)}.
    \end{align*}
\end{theorem}
\begin{proof}
    For $R>0$ let $E^\alpha_R$ be the Euclidean spherical means given by
    \begin{align*}
        E^\alpha_R(g)&=\int_{\bR^n}D_\alpha(1-|u|^2)\,g(\cdot-Ru)\,\d u\\
        &=R^{2-n-2\alpha}\int_{\bR^n}D_\alpha(R^2-|\cdot-u|^2)\,g(u)\,\d u
    \end{align*}
    and let $\fM^\alpha$ denote the associated maximal operators. We adopt the coordinates
    \begin{align}\label{eq:S3corcha}
        R=X\sinh t,\qquad Z=X\cosh t
    \end{align}
    from \cite[Section~3]{WY26localsmoothing}. For $(v,X),(w,Y)\in\bH^n$, these coordinates give
    \begin{align*}
        2XY\big(\cosh t-\cosh d((v,X),(w,Y))\big)=R^2-|v-w|^2-(Z-Y)^2.
    \end{align*}
    Combining this identity with \eqref{eq:S2defhypsphmea} and \eqref{eq:S2defker}, we obtain
    \begin{align}\label{eq:S3relEuhypsphmea}
        M^\alpha_t(f)(v,X)=2X^{n+\alpha-1}\left(\cosh \frac t2\right)^{2\alpha}E^\alpha_R(g)(v,Z),
    \end{align}
    where $g(w,Y):=Y^{1-\alpha-n}f(w,Y)$ for $Y>0$ and $g$ is entended by zero to $Y\leq 0$.

    We then choose points $\{z_\nu\}_\nu\subset \bH^n$ such that the geodesic balls $B(z_\nu,1/2)$ are pairwise disjoint and that $\bigcup_\nu B(z_\nu,1)=\bH^n$. Let $\{\chi_\nu\}_\nu$ be a partition of unity with $\supp \chi_\nu\subset B(z_\nu,1)$. Define $\Phi_\nu(x):=z_\nu\cdot x$. Since the spherical means $M^\alpha_t$ commute with left translation,
    \begin{align*}
        M^\alpha_t(f\chi_\nu)=(M^\alpha_t[(f\chi_\nu)\circ\Phi_\nu])\circ\Phi_\nu^{-1}.
    \end{align*}
    For $(v,X)\in B(\0,11)$ and $0<t\leq 10$, we have $X\in[\e^{-11},\e^{11}]$ and $0<R\leq R_0:=\e^{11}\sinh 10$. The change of variables \eqref{eq:S3corcha} also yields
    \begin{align*}
        \d X\d t=\left|\frac{\partial(X,t)}{\partial(Z,R)}\right|\d Z\d R=X^{-1}\d Z\d R\sim \d Z\d R.
    \end{align*}
    By \eqref{eq:S2suppker}, $\supp M^\alpha_t(f\chi_\nu)\subset B(z_\nu,11)$ for $0<t\leq 10$. The balls $\{B(z_\nu,11)\}_\nu$ have bounded overlap, so if follows from \eqref{eq:S3relEuhypsphmea} that
    \begin{align}\label{eq:S3boundhypsphbyEu}
        \left\|\sup_{0<t\leq 10}|M^\alpha_t(f)|\right\|^{q_n}_{L^{q_n}(\bH^n)}&\lesssim\sum_\nu\left\|\sup_{0<t\leq 10}|M^\alpha_t(f\chi_\nu)|\right\|^{q_n}_{L^{q_n}(B(z_\nu,11))}\\
        &=\sum_\nu\left\|\sup_{0<t\leq 10}|M^\alpha_t[(f\chi_\nu)\circ\Phi_\nu]|\right\|^{q_n}_{L^{q_n}(B(\0,11))}\notag\\
        &\lesssim_\alpha\sum_\nu\int_{B(\0,11)}\sup_{0<R\leq R_0}|E^\alpha_R(g_\nu)(v,Z_R(X))|^{q_n}\d v\d X,\notag
    \end{align}
    where $g_\nu=Y^{1-\alpha-n}(f\chi_\nu)\circ\Phi_\nu$ for $Y>0$, extended by $0$ to $Y\leq 0$, and $Z_R(X)=\sqrt{X^2+R^2}$.

    To bound the integrals on the right, we decompose the spherical means $E^\alpha_t$ into dyadic frequency pieces. In view of \cite[p. 338 and 518]{Ste93book}, $E^\alpha_R=m^\alpha(R\sqrt{-\Delta_{\bR^n}})$ with
    \begin{align*}
        m^\alpha(\lambda)=2^{\frac{n-2}2+\alpha}\uppi^{\frac n2}\frac{J_{\frac{n-2}2+\alpha}(\lambda)}{\lambda^{\frac{n-2}2+\alpha}}=\e^{\i\lambda}a^\alpha(\lambda)+\e^{-\i\lambda}a^\alpha(-\lambda),
    \end{align*}
    where $J_\mu$ is the Bessel function of order $\mu$ and $a^\alpha\in S^{-\Real\alpha-\frac{n-1}2}$ on $\bR$. Let $\{\beta_j\}_{j\in\bZ_{\geq 0}}$ be an inhomogeneous dyadic partition of unity defined in \cite[p. 6]{WY26localsmoothing}). Set $m^\alpha_j:=\beta_jm^\alpha$, $a^\alpha_j=\beta_ja^\alpha$, $E^\alpha_{R,j}:=m^\alpha_j(R\sqrt{-\Delta_{\bR^n}})$. Then
    \begin{align}\label{eq:S3EuLSdecI}
        {}&\left(\int_{B(\0,11)}\sup_{0<R\leq R_0}|E^\alpha_R(g)(v,Z_R(X))|^{q_n}\d v\d X\right)^{\frac1{q_n}}\\
        {}&\qquad\lesssim\sum_{j=0}^\infty\left(\vphantom{\int_{B(\0,11)}\sup_{0<R\leq R_0}|E^\alpha_{R,j}(g)(v,Z_R(X))|^{q_n}\d v\d X}\right.\!\underbrace{\int_{B(\0,11)}\sup_{0<R\leq R_0}|E^\alpha_{R,j}(g)(v,Z_R(X))|^{q_n}\d v\d X}_{\bI_j}\!\left.\vphantom{\int_{B(\0,11)}\sup_{0<R\leq R_0}|E^\alpha_{R,j}(g)(v,Z_R(X))|^{q_n}\d v\d X}\right)^{\frac1{q_n}}.\notag
    \end{align}

    Since $m^\alpha_0$ is a smooth, even functions with compact support on $\bR$, the kernel of $E^\alpha_{R,0}$ is bounded by $C_N R^{-n}(2+|\cdot|/R)^{-N}$ for each $N$. Also, $|Z_R(X)-X|\leq R$, so by \cite[Theorem~2.1.10]{Gra14GTM249},
    \begin{align}\label{eq:S3lowfre}
        \bI_0\lesssim \int_{\bR^n}\big(\cM_{\mathrm{HL}}(g)(v,X)\big)^{q_n}\d v\d X\lesssim \|g\|^{q_n}_{L^{q_n}(\bR^n)},
    \end{align}
    where $\cM_{\mathrm{HL}}$ is the Hardy--Littlewood maximal operator on $\bR^n$, which is bounded on $L^{q_n}(\bR^n)$.

    Fix $j\in\bZ_+$. Under Hypothesis~\ref{hypo:EuLS}, we claim that
    \begin{align}\label{eq:S3claest}
        \bI_j\lesssim_{\alpha,\varepsilon}2^{\left(\varepsilon+\frac1{q_n}-\frac{n-1}2-\Real\alpha\right)q_nj}\|g\|^{q_n}_{L^{q_n}(\bR^n)}.
    \end{align}
    Indeed, for each $\ell\in\bZ$ with $\ell\leq\lfloor\log_2R_0\rfloor$, we set
    \begin{align*}
        \tbI_{j,\ell}:=\int_{B(\0,11)}\sup_{2^\ell\leq R\leq2^{\ell+1}}|E^\alpha_{R,j}(g)(v,Z_R(X))|^{q_n}\d v\d X.
    \end{align*}
    Note that
    \begin{align*}
        Z_R'(X)=\frac X{Z_R(X)}\sim 1,\qquad\partial_RZ_R(X)=\frac R{Z_R(X)}\lesssim 1\qquad\text{for }(v,X)\in B(\0,11),
    \end{align*}
    so the Sobolev inequality in Lemma~\ref{lem:S2Sobine} yields that
    \begin{align}
        \tbI_{j,\ell}\lesssim{}&2^{-\ell}\int_{2^\ell}^{2^{\ell+1}}\int_{B(\0,11)}|E^\alpha_{R,j}(g)(v,Z_R(X))|^{q_n}\d v\d X\label{eq:S3IdecJKL}\\
        {}&\quad+\left(\int_{2^\ell}^{2^{\ell+1}}\int_{B(\0,11)}|E^\alpha_{R,j}(g)(v,Z_R(X))|^{q_n}\d v\d X\right)^{1-\frac1{q_n}}\notag\\
        {}&\qquad\times\left(\int_{2^\ell}^{2^{\ell+1}}\int_{B(\0,11)}|\partial_R[E^\alpha_{R,j}(g)(v,Z_R(X))]|^{q_n}\d v\d X\right)^{\frac1{q_n}}\notag\\
        \lesssim{}&2^{-\ell}\underbrace{\int_{2^\ell}^{2^{\ell+1}}\int_{\bR^n}|E^\alpha_{R,j}(g)(v,\tX)|^{q_n}\d v\d\tX}_{\bJ_{j,\ell}}\notag\\
        {}&\quad+\bJ_{j,\ell}^{1-\frac1{q_n}}\left[\vphantom{\int_{2^\ell}^{2^{\ell+1}}\int_{\bR^n}|[\partial_RE^\alpha_{R,j}](g)(v,\tX)]|^{q_n}\d v\d\tX}\right.\!\underbrace{\int_{2^\ell}^{2^{\ell+1}}\int_{\bR^n}|[\partial_RE^\alpha_{R,j}](g)(v,\tX)]|^{q_n}\d v\d\tX}_{\bK_{j,\ell}}\notag\\
        {}&\qquad\qquad\qquad+\underbrace{\int_{2^\ell}^{2^{\ell+1}}\int_{\bR^n}|[\nabla E^\alpha_{R,j}(g)](v,\tX)]|^{q_n}\d v\d\tX}_{\bL_{j,\ell}}\!\left.\vphantom{\int_{2^\ell}^{2^{\ell+1}}\int_{\bR^n}|[\nabla E^\alpha_{R,j}(g)](v,\tX)]|^{q_n}\d v\d\tX}\right]^{\frac1{q_n}}.\notag
    \end{align}
    
    It follows from the H\"ormander--Mikhlin multiplier theorem (cf. \cite[Theorem~6.2.7]{Gra14GTM249}) that
    \begin{align*}
        \|a^\alpha_j(R\sqrt{-\Delta_{\bR^n}})\|_{L^{q_n}(\bR^n)\to L^{q_n}(\bR^n)}\lesssim_\alpha2^{\left(-\frac{n-1}2-\Real\alpha\right)j}\qquad\text{uniformly in }R,
    \end{align*}
    so scaling and Hypothesis~\ref{hypo:EuLS} yield
    \begin{align*}
        \bJ_{j,\ell}&\lesssim\sum_\pm\int_{2^\ell}^{2^{\ell+1}}\left\|a^\alpha_j(\pm R\sqrt{-\Delta_{\bR^n}})\,\e^{\pm\i R\sqrt{-\Delta_{\bR^n}}}(g)\right\|^{q_n}_{L^{q_n}(\bR^n)}\d R\\
        &\lesssim_\alpha2^{\left(-\frac{n-1}2-\Real\alpha\right)q_nj}\sum_\pm\int_{2^\ell}^{2^{\ell+1}}\left\|\e^{\pm\i R\sqrt{-\Delta_{\bR^n}}}\tbeta(2^{\ell-j}\sqrt{-\Delta_{\bR^n}})(g)\right\|^{q_n}_{L^{q_n}(\bR^n)}\d R\\
        &=2^{(1+n)\ell}2^{\left(-\frac{n-1}2-\Real\alpha\right)q_nj}\sum_\pm\int_1^2\left\|\e^{\pm\i R\sqrt{-\Delta_{\bR^n}}}\tbeta(2^{-j}\sqrt{-\Delta_{\bR^n}})[g(2^\ell\cdot)]\right\|^{q_n}_{L^{q_n}(\bR^n)}\d R\\
        &\lesssim_\varepsilon2^{(1+n)\ell}2^{\left(-\frac{n-1}2-\Real\alpha\right)q_nj}\|\tbeta(2^{-j}\sqrt{-\Delta_{\bR^n}})[g(2^\ell\cdot)]\|^{q_n}_{W^{q_n}_\varepsilon(\bR^n)}\\
        &\lesssim2^\ell2^{\left(\varepsilon-\frac{n-1}2-\Real\alpha\right)q_nj}\|\tbeta(2^{\ell-j}\sqrt{-\Delta_{\bR^n}})(g)\|^{q_n}_{L^{q_n}(\bR^n)},
    \end{align*}
    where $\tbeta\in C^\infty_c(\bR)$ is supported in $\{2^{-10}\leq|\cdot|\leq 2^{10}\}$ and equal $1$ on $\bigcup_{R\in[1,2]}\supp\beta_j(2^jR\cdot)$. The same arguments give
    \begin{align*}
        \bK_{j,\ell}+\bL_{j,\ell}\lesssim_{\alpha,\varepsilon}2^{(1-q_n)\ell}2^{\left(\varepsilon+1-\frac{n-1}2-\Real\alpha\right)q_nj}\|\tbeta(2^{\ell-j}\sqrt{-\Delta_{\bR^n}})(g)\|^{q_n}_{L^{q_n}(\bR^n)}.
    \end{align*}
    Substituting these estimates into \eqref{eq:S3IdecJKL}, we obtain
    \begin{align*}
        \tbI_{j,\ell}\lesssim_{\alpha,\varepsilon}2^{\left(\varepsilon+\frac1{q_n}-\frac{n-1}2-\Real\alpha\right)q_nj}\|\tbeta(2^{\ell-j}\sqrt{-\Delta_{\bR^n}})(g)\|^{q_n}_{L^{q_n}(\bR^n)}.
    \end{align*}
    Since $q_n\geq 2$, the inclusion $\ell^2\subset\ell^{q_n}$ and the Littlewood--Paley inequality (cf. \cite[Theorem~6.1.2]{Gra14GTM249}) yield
    \begin{align*}
        \bI_j&\leq \sum_{\ell=-\infty}^{\lfloor\log_2R_0\rfloor}\tbI_{j,\ell}\\
        &\lesssim_{\alpha,\varepsilon}2^{\left(\varepsilon+\frac1{q_n}-\frac{n-1}2-\Real\alpha\right)q_nj}\sum_{\ell\in\bZ}\|\tbeta(2^{\ell-j}\sqrt{-\Delta_{\bR^n}})(g)\|^{q_n}_{L^{q_n}(\bR^n)}\\
        &\lesssim2^{\left(\varepsilon+\frac1{q_n}-\frac{n-1}2-\Real\alpha\right)q_nj}\left\|\left(\sum_{\ell\in\bZ}|\tbeta(2^{\ell-j}\sqrt{-\Delta_{\bR^n}})(g)|^2\right)^{\frac12}\right\|^{q_n}_{L^{q_n}(\bR^n)}\\
        &\lesssim2^{\left(\varepsilon+\frac1{q_n}-\frac{n-1}2-\Real\alpha\right)q_nj}\|g\|^{q_n}_{L^{q_n}(\bR^n)},
    \end{align*}
    which is the claimed estimate \eqref{eq:S3claest}.

    For $\Real\alpha>A_n(q_n)$, we choose $\varepsilon=(\Real\alpha-A_n(q_n))/2$. Combining \eqref{eq:S3lowfre} and \eqref{eq:S3claest} with \eqref{eq:S3boundhypsphbyEu} and \eqref{eq:S3EuLSdecI}, we derive
    \begin{align*}
        \left\|\sup_{0<t\leq 10}|M^\alpha_t(f)|\right\|^{q_n}_{L^{q_n}(\bH^n)}&\lesssim_\alpha\sum_\nu\|g_\nu\|^{q_n}_{L^{q_n}(\bR^n)}\\
        &\lesssim\sum_\nu\|(f\chi_\nu)\circ\Phi_\nu\|^{q_n}_{L^{q_n}(\bH^n)}\\
        &=\sum_\nu\|f\chi_\nu\|^{q_n}_{L^{q_n}(B(z_\nu,1))}\lesssim \|f\|^{q_n}_{L^{q_n}(\bH^n)},
    \end{align*}
    as desired.
\end{proof}

\section{Estimates for large radii}\label{sec:4}

In this section, we shall show the following estimate for the maximal operators over unit intervals at large radii.
\begin{theorem}\label{thm:S4main}
    Suppose Hypothesis~\ref{hypo:EuLS} holds. Then for $T\geq 10$ and $\Real\alpha>A_n(q_n)$,
    \begin{align*}
        \left\|\sup_{T\leq t\leq T+1}|M^\alpha_t(f)|\right\|_{L^{q_n}(\bH^n)}\lesssim_\alpha T\,\e^{-\frac{n-1}{q_n}T} \|f\|_{L^{q_n}(\bH^n)}.
    \end{align*}
\end{theorem}

To express the spherical means in \eqref{eq:S2defhypsphmea} as oscillatory integrals, we first decompose their kernels by height. For two points $x,y\in\bH^n$, the decomposition in \cite[Section~4]{WY26localsmoothing} gives
\begin{align*}
    K^\alpha_t(d(x,y))=\sum_{k\in\bZ}\underbrace{K^\alpha_t(d(y^{-1}x,\0))\, \chi(\phi(y^{-1}x)+T-2k)}_{K^\alpha_{t,k}(y^{-1}x)},
\end{align*}
where $\chi\in C^\infty_c([-2,2])$ satisfies $\sum_{k\in\bZ}\chi(\cdot-2k)\equiv 1$ on $\bR$, and $\phi(v,X):=-\log X$. The localized kernels $K^\alpha_{t,k}$ have the following support properties .
\begin{lemma}\label{lem:S4kersupp}
    Let $k\in\bZ$. Then $K^\alpha_{t,k}\not\equiv 0$ only if
    \begin{align}\label{eq:S4kcon}
        -\frac32\leq k\leq T+\frac32.
    \end{align}

    In addition, for such $k$, suppose $y^{-1}x\in \supp K^\alpha_{t,k}$ and set $x':=x\cdot (0,\e^k)$ and $y':=y\cdot(0,\e^{T-k})$. Then
    \begin{align*}
        (x')^{-1}y'\in U:=\{(w,Y)\in\bH^n:|w|\leq\sqrt2\e^{\frac32},\e^{-2}\leq Y\leq \e^2\}.
    \end{align*}
\end{lemma}
\begin{proof}
    Apply \eqref{eq:S2suppker} argue as in the proof of \cite[Lemma~4.3]{WY26localsmoothing}.
\end{proof}

By Lemma~\ref{lem:S4kersupp}, only $O(T)$ terms in $\{K^\alpha_{t,k}(y^{-1}x)\}_{k\in\bZ}$ contribute, so the following estimate implies Theorem~\ref{thm:S4main}.
\begin{proposition}\label{prop:S4heilocmain}
    Suppose Hypothesis~\ref{hypo:EuLS} holds. Then for $T\geq 10$ and $\Real\alpha>A_n(q_n)$ and every $k$ as in \eqref{eq:S4kcon},
    \begin{align*}
        \left\|\sup_{T\leq t\leq T+1}|f*K^\alpha_{t,k}|\right\|_{L^{q_n}(\bH^n)}\lesssim_\alpha\e^{-\frac{n-1}{q_n}T}\|f\|_{L^{q_n}(\bH^n)}.
    \end{align*}
\end{proposition}

To show Proposition~\ref{prop:S4heilocmain}, we first localize the kernels in the following coordinates \eqref{eq:S4corcha} and then decompose them into dyadic frequency pieces.

We set
\begin{align}\label{eq:S4corcha}
    (v,X)=x':=x\cdot (0,\e^k),\qquad (w,Y)=y':=y\cdot(0,\e^{T-k}).
\end{align}
Then
\begin{align}\label{eq:S4meacha}
    \begin{array}{c}
        \d V(x)=\e^{(n-1)k}\d V(x')=\e^{(n-1)k}X^{-n}\d v\d X,\smallskip\\
        \d V(y)=\e^{(n-1)(T-k)}\d V(y')=\e^{(n-1)(T-k)}Y^{-n}\d w\d Y.
    \end{array}
\end{align}
Define the localized kernels by
\begin{align}\label{eq:S4defkerloc}
    K^{\alpha,\nu}_{t,k}(x',y'):={}&\pi^0_\nu(x')\,\eta^0_\nu(y')\,K^\alpha_{t,k}\big((0,\e^{T-k})\cdot (y')^{-1}x'\cdot(0,\e^{-k})\big),
\end{align}
where $\pi^0_\nu$ and $\eta^0_\nu$ are the cutoffs defined in \cite[p. 10]{WY26localsmoothing} with $\cU=\{(v,X)\in\bH^n:|v|\leq 1/4,\e^{-1/4}<X<\e^{1/4}\}$ and $\cV=\{(w,Y)\in\bH^n:|w|\leq 1+\sqrt2\e^{\frac52},\e^{-3}<Y<\e^3\}$.

We also introduce the variables
\begin{align}\label{eq:S4corchaBS}
    \kappa:=\e^{k-T},\qquad B:=X\e^{T-t-2k},\qquad S:=X\e^{-T}(\e^t-\e^{-t}).
\end{align}
For $k$ satisfying \eqref{eq:S4kcon} and $(v,X)\in \supp\pi^0_\nu$, these variables satisfy
\begin{align}\label{eq:S4corran}
    0<\kappa,B\lesssim 1,\qquad S\sim 1.
\end{align}
The corresponding measure is given by
\begin{align}\label{eq:S4meachaBSXt}
    \d v\d B\d S=\left|\det\frac{\partial(B,S)}{\partial(X,t)}\right|\d v\d X\d t=2X^{1+n}\e^{-2k}\d V(x')\d t.
\end{align}

We write
\begin{align*}
    \cosh d(x,y)-\cosh t&=\frac{\e^{-2k}X^2+\kappa^2Y^2+|v-w|^2-(S+2\kappa^2B)Y}{2\e^{-T}XY}\\
    &=\frac{F_\kappa(v,B,S,w,Y)}{2\e^{-T}XY},
\end{align*}
where
\begin{align*}
    F_\kappa(v,B,S,w,Y)=\kappa^2(B-Y)^2+S(B-Y)+|v-w|^2.
\end{align*}
By \eqref{eq:S1defsphmea}, \eqref{eq:S4meacha} and the homogeneity of $D_\alpha$,
\begin{align*}
    K^{\alpha,\nu}_{t,k}(x',y')\,\d V(y')={}&K^{\alpha,\nu}_{t,k}(x',y')\,Y^{-n}\d w\d Y\\
    ={}&\e^{-(n-1)T}A_{\alpha,T}(t)\,\pi^0_\nu(x')\,\eta^0_\nu(y')\, X^{1-\alpha}Y^{1-\alpha-n}\\
    {}&\qquad\times\chi\!\left(\log\frac YX\right)D_\alpha(-F_\kappa(v,B,S,w,Y))\,\d w\d Y\\
    ={}&\frac{\e^{-(n-1)T}}{2\uppi}A_{\alpha,T}(t)\int_{\bR}\pi^0_\nu(x')\,\eta^0_\nu(y')\, X^{1-\alpha-\i\rho}Y^{1-\alpha-n+\i\rho}\\
    {}&\qquad\times D_\alpha(-F_\kappa(v,B,S,w,Y))\,\widehat\chi(\rho)\,\d\rho\,\d w\d Y,
\end{align*}
where
\begin{align*}
    A_{\alpha,T}(t)=2\e^{(n+\alpha-2)T}\e^{\alpha t}(\e^t-1)^{-2\alpha}(\sinh t)^{2-n}.
\end{align*}
For $0\leq t-T\leq 1$, we have
\begin{align}\label{eq:S4estconTt}
    |A_{\alpha,T}(t)|+|A'_{\alpha,T}(t)|\lesssim_\alpha1.
\end{align}

By \cite[Example~7.1.17]{Hor03fourbookI},
\begin{align*}
    \big(D_\alpha(-\cdot)\big)\sphat(\theta)=\e^{\frac{\i\uppi}2\alpha\sgn\theta}|\theta|^{-\alpha},\qquad\theta\ne 0.
\end{align*}
Choose a cutoff $\omega\in C^\infty_c(\bR)$ independent of $k,T$ that equals to $1$ on a neighborhood of $\{F_\kappa(v,B,S,w,Y)\in\bR:(v,X)\in\cU,(w,Y)\in\cV,0\leq t-T\leq 1\}$. Since the function $(1-\omega)D_\alpha(-\cdot)$ is a smooth symbol of order $\Real\alpha-1$, it follows from the classical estimates for Fourier transforms of symbols \cite[p.~241]{Ste93book} that $\big((1-\omega)D_\alpha(-\cdot)\big)\sphat$ and all its derivatives are rapidly decreasing at high frequencies. Moreover, the distribution $\omega D_\alpha(-\cdot)$ is compactly supported, so its Fourier transform is smooth. Thus
\begin{align}\label{eq:S4dissymest}
    \left|\big[\big(\omega D_\alpha(-\cdot)\big)\sphat\big]^{(h)}(\theta)\right|\lesssim_{\alpha,h}(1+|\theta|)^{-\Real\alpha-h},\qquad\theta\in\bR,\ h\in\bZ_{\geq 0}.
\end{align}

Using the same inhomogeneous dyadic partition of unity $\{\beta_j\}_{j\in\bZ_{\geq 0}}$ as in Section~\ref{sec:3}, we define the dyadic kernels
\begin{align}
    K^{\alpha,\nu}_{t,k,j}(x',y'):={}&\frac{\e^{-(n-1)T}}{2\uppi}A_{\alpha,T}(t)\int_{\bR}\pi^0_\nu(x')\,\eta^0_\nu(y')\,X^{1-\alpha-\i\rho}Y^{1-\alpha-n+\i\rho}\widehat\chi(\rho)\label{eq:S4defdyaker}\\
    &\qquad\qquad\qquad\qquad\times \big[\beta_j\,\big(\omega D_\alpha(-\cdot)\big)\sphat\big]\spcheck(F_\kappa(v,B,S,w,Y))\,\d\rho\notag\\
    =:{}&\frac{\e^{-(n-1)T}}{2\uppi}A_{\alpha,T}(t)\int_{\bR}\pi^{0,\rho}_\nu(x')\,\eta^{0,\rho}_\nu(y')\,\widehat\chi(\rho)\notag\\
    {}&\qquad\qquad\qquad\qquad\times\int_{\bR}\e^{\i\theta F_\kappa(v,B,S,w,Y)}a^\alpha_j(\theta)\,\d\theta\,\d \rho,\notag
\end{align}
which gives the decomposition
\begin{align}\label{eq:S4dyadec}
    K^{\alpha,\nu}_{t,k}(x',y')\,\d V(y')=\sum_{j=0}^\infty K^{\alpha,\nu}_{t,k,j}(x',y')\,\d w\d Y,
\end{align}
where
\begin{align*}
    \pi^{0,\rho}_\nu(x')=\pi^0_\nu(x')\,X^{1-\alpha-\i\rho},\qquad\eta^{0,\rho}_\nu(y')=\eta^0_\nu(y')\,Y^{1-\alpha-n+\i\rho},
\end{align*}
and the amplitudes $a^\alpha_j=(2\uppi)^{-1}\beta_j\,\big(\omega D_\alpha(-\cdot)\big)\sphat$ satisfy the symbol estimates
\begin{align*}
    \left|(a^\alpha_j)^{(h)}(\theta)\right|\lesssim_{\alpha,\gamma,h}\begin{cases}
        2^{\left(-\Real\alpha-h\right)j}\1_{[2^{j-1},2^{j+1}]}(|\theta|), & j\in\bZ_+\\
        \1_{[0,2]}(|\theta|), & j=0
    \end{cases}\qquad\text{for }h\in\bZ_{\geq 0}
\end{align*}
in view of \eqref{eq:S4dissymest}. For each $(t,x')$, \eqref{eq:S4dyadec} holds in the sense of distributions in $y'$ because $\nabla_{w,Y}F_\kappa\ne 0$ on $\{F_\kappa=0\}$.

The following lemma bounds each dyadic piece $K^{\alpha,\nu}_{t,k,j}$.
\begin{lemma}\label{lem:S4dyaest}
    Suppose Hypothesis~\ref{hypo:EuLS} holds. Then for all $\varepsilon>0$ and $j\in\bZ_{\geq 0}$,
    \begin{align*}
    {}&\left(\int_{\bH^n}\sup_{T\leq t\leq T+1}\left|\int_{\bH^n}f(y')\,K^{\alpha,\nu}_{t,k,j}(x',y')\,\d w\d Y\right|^{q_n}\d V(x')\right)^{\frac1{q_n}}\\
    {}&\qquad\lesssim_{\varepsilon,\alpha}\e^{-(n-1)T}\e^{\frac2{q_n}k} 2^{\left(\varepsilon+A_n(q_n)-\Real\alpha\right)j}\|f\|_{L^{q_n}(\cV)}.
\end{align*}
\end{lemma}
\begin{proof}    
    We choose a cutoff $\zeta\in C^\infty_c(\bR^{n-1}\times\bR\times\bR_+\times \bR^{n-1}\times\bR_+)$ independent of $k$ and $T$ such that
    \begin{align*}
        \zeta\equiv 1\qquad\text{on}\qquad(\text{all the images of $\cU\times [T,T+1]$ under \eqref{eq:S4corchaBS}})\times \cV,
    \end{align*}
    and set
    \begin{align}\label{eq:S4defR}
        \cR^\alpha_{j,\kappa}(g)(v,B,S):=\int_{\bR^n}\int_{\bR}\e^{\i\theta F_\kappa(v,B,S,w,Y)}\zeta(v,B,S,w,Y)\,a^\alpha_j(\theta)\, g(w,Y)\,\d\theta\d w\d Y
    \end{align}
    and
    \begin{align}\label{eq:S4deftR}
        \tcR^\alpha_{j,\kappa}(g)(v,B,S):=\partial_t[\cR^\alpha_{j,\kappa}(g)(v,B,S)]=L_\kappa[\cR^\alpha_{j,\kappa}(g)](v,B,S),
    \end{align}
    where $L_\kappa=-B\partial_B+(S+2\kappa^2B)\partial_S$. In view of \eqref{eq:S4corchaBS}, $\partial_tB=-B$ and $\partial_tS=X\e^{-T}(\e^t+\e^{-t})$, so $\tcR^\alpha_{j,\kappa}$ can be rewritten as
    \begin{align*}
        \tcR^\alpha_{j,\kappa}(g)(v,B,S)=\int_{\bR^n}\int_{\bR}\e^{\i\theta F_\kappa(v,B,S,w,Y)}\ta^\alpha_{\kappa,j}(\theta,v,B,S,w,Y)\, g(w,Y)\,\d\theta\d w\d Y,
    \end{align*}
    where the amplitudes $\ta^\alpha_{\kappa,j}=(L_\kappa\zeta-\i\theta SY\zeta)\,a^\alpha_j$ satisfy
    \begin{align*}
        |\partial^h_\theta\partial^\gamma_{v,B,S,w,Y}\ta^\alpha_{\kappa,j}(\theta,v,B,S,w,Y)|\lesssim_{\alpha,\gamma,h}\begin{cases}
            2^{\left(1-\Real\alpha-h\right)j}\1_{[2^{j-1},2^{j+1}]}(|\theta|), & j\in\bZ_+,\\
            \1_{[0,2]}(|\theta|), & j=0.
        \end{cases}
    \end{align*}
    
    For $j\in\bZ_+$, it follows from \cite[Proposition~4.7]{WY26localsmoothing} that, under Hypothesis~\ref{hypo:EuLS},
    \begin{align}\label{eq:S4estR}
        \|\cR^\alpha_{j,\kappa}(g)\|_{L^{q_n}(\bR^{n-1}\times\bR\times \bR_+)}\lesssim_{\varepsilon,\alpha}2^{\left(\varepsilon-\Real\alpha-\frac{n-1}2\right)j}\|g\|_{L^{q_n}(\bR^{n-1}\times\bR)}
    \end{align}
    and
    \begin{align}\label{eq:S4estRder}
        \|\tcR^\alpha_{j,\kappa}(g)\|_{L^{q_n}(\bR^{n-1}\times\bR\times \bR_+)}\lesssim_{\varepsilon,\alpha}2^{\left(\varepsilon+1-\Real\alpha-\frac{n-1}2\right)j}\|g\|_{L^{q_n}(\bR^{n-1}\times\bR)}.
    \end{align}
    For $j=0$, both kernels of $\cR^\alpha_{0,\kappa}$ and $\tcR^\alpha_{0,\kappa}$ are uniformly bounded and compactly supported, so Schur's test yields \eqref{eq:S4estR} and \eqref{eq:S4estRder} in this case as well.
    
    We now change variables from $(X,t)$ to $(B,S)$ using \eqref{eq:S4corchaBS}. The cutoffs $\pi^{0,\rho}_\nu$ are uniformly bounded on $\bH^n$. Combining \eqref{eq:S4meachaBSXt}, \eqref{eq:S4estconTt}, \eqref{eq:S4defdyaker}, \eqref{eq:S4defR} and \eqref{eq:S4deftR} with \eqref{eq:S4estR} and \eqref{eq:S4estRder}, we derive
    \begin{align*}
        {}&\left(\int_T^{T+1}\int_{\bH^n}\left|\int_{\bH^n}f(y')\,K^{\alpha,\nu}_{t,k,j}(x',y')\,\d w\d Y\right|^{q_n}\d V(x')\d t\right)^{\frac1{q_n}}\\
        {}&\qquad\lesssim_{\varepsilon,\alpha} \e^{-(n-1)T}\e^{\frac2{q_n}k} \int_{\bR}|\widehat\chi(\rho)|\,\|\cR^\alpha_{j,\kappa}(\eta^{0,\rho}f)\|_{L^{q_n}(\bR^{n-1}\times\bR\times \bR_+)}\d\rho\\
        {}&\qquad\lesssim_{\varepsilon,\alpha}\e^{-(n-1)T}\e^{\frac2{q_n}k} 2^{\left(\varepsilon-\Real\alpha-\frac{n-1}2\right)j}\|f\|_{L^{q_n}(\cV)}
    \end{align*}
    and
    \begin{align*}
        {}&\left(\int_T^{T+1}\int_{\bH^n}\left|\partial_t\int_{\bH^n}f(y')\,K^{\alpha,\nu}_{t,k,j}(x',y')\,\d w\d Y\right|^{q_n}\d V(x')\d t\right)^{\frac1{q_n}}\\
        {}&\qquad\lesssim_{\varepsilon,\alpha} \e^{-(n-1)T}\e^{\frac2{q_n}k} \int_{\bR}|\widehat\chi(\rho)|\left(\vphantom{+\|\tcR^\alpha_{j,\kappa}(\eta^{0,\rho}f)\|_{L^{q_n}(\bR^{n-1}\times\bR\times \bR_+)}}\|\cR^\alpha_{j,\kappa}(\eta^{0,\rho}f)\|_{L^{q_n}(\bR^{n-1}\times\bR\times \bR_+)}\right.\\
        {}&\qquad\qquad\qquad\qquad\qquad\qquad\left.+\|\tcR^\alpha_{j,\kappa}(\eta^{0,\rho}f)\|_{L^{q_n}(\bR^{n-1}\times\bR\times \bR_+)}\right)\d\rho\\
        {}&\qquad\lesssim_{\varepsilon,\alpha}\e^{-(n-1)T}\e^{\frac2{q_n}k} 2^{\left(\varepsilon+1-\Real\alpha-\frac{n-1}2\right)j}\|f\|_{L^{q_n}(\cV)}.
    \end{align*}
    Applying Lemma~\ref{lem:S2Sobine} to these two estimates completes the proof.
\end{proof}
\begin{proof}[Proof of Proposition~\ref{prop:S4heilocmain}]
    Let $f\in C^\infty_c(\bH^n)$ and $\Real\alpha>A_n(q_n)$. By \eqref{eq:S4dyadec}, Lemma~\ref{lem:S4dyaest} with $\varepsilon=(\Real\alpha-A_n(q_n))/2$ and \eqref{eq:S4meacha}, we have
    \begin{align*}
        {}&\left(\int_{\bH^n}\sup_{T\leq t\leq T+1}\left|\int_{\bH^n}f(y')\,K^{\alpha,\nu}_{t,k}(x',y')\,\d V(y')\right|^{q_n}\d V(x')\right)^{\frac1{q_n}}\\
        {}&\qquad\leq\sum_{j=0}^\infty\left(\int_{\bH^n}\sup_{T\leq t\leq T+1}\left|\int_{\bH^n}f(y')\,K^{\alpha,\nu}_{t,k,j}(x',y')\,\d w\d Y\right|^{q_n}\d V(x')\right)^{\frac1{q_n}}\\
        {}&\qquad\lesssim \e^{-(n-1)T}\e^{\frac2{q_n}k}\|f\|_{L^{q_n}(\cV)}.
    \end{align*}
    Returing to the original coordinates and summing the localized estimates via \eqref{eq:S4corcha}--\eqref{eq:S4defkerloc}, we obtain
    \begin{align}
        {}&\!\!\!\!\!\!\!\!\!\!\!\!\!\!\!\!\int_{\bH^n}\sup_{T\leq t\leq T+1}|f*K^\alpha_{t,k}(x)|^{q_n}\,\d V(x)\notag\\
        {}&=\e^{(n-1)k}\e^{(n-1)(T-k)q_n}\int_{\bH^n}\sup_{T\leq t\leq T+1}\left|\int_{\bH^n}f(y'\cdot(0,\e^{k-T}))\right.\notag\\
        {}&\qquad\qquad\qquad\quad \times \left.\vphantom{\int_{\bH^n}} K^\alpha_{t,k}\big((0,\e^{T-k})\cdot(y')^{-1}x'\cdot(0,\e^{-k})\big)\,\d V(y')\right|^{q_n}\d V(x')\notag\\
        {}&\lesssim\e^{(n-1)k+(n-1)(T-k)q_n}\sum_\nu\int_{\bH^n}\sup_{T\leq t\leq T+1}\left|\int_{\bH^n}f(y'\cdot(0,\e^{k-T}))\,\pi_\nu(x')\,\eta_\nu(y')\right.\label{eq:S4con1stine}\\
        {}&\qquad\qquad\qquad\quad \times \left.\vphantom{\int_{\bH^n}} K^\alpha_{t,k}\big((0,\e^{T-k})\cdot(y')^{-1}x'\cdot(0,\e^{-k})\big)\,\d V(y')\right|^{q_n}\d V(x')\notag\\
        {}&=\e^{(n-1)k+(n-1)(T-k)q_n}\label{eq:S4con2ndequ}\\
        {}&\quad\times\sum_\nu\int_{\bH^n}\sup_{T\leq t\leq T+1}\left|\int_{\cV}f(z_\nu y'\cdot(0,\e^{k-T}))\,K^{\alpha,\nu}_{t,k}(x',y')\,\d V(y')\right|^{q_n}\d V(x')\notag\\
        {}&\lesssim \e^{(n-1)k+(n-1)(T-k)q_n-(n-1)q_nT+2k}\sum_\nu\|f(z_\nu\cdot(\cdot)\cdot(0,\e^{k-T}))\|^{q_n}_{L^{q_n}(\cV)}\notag\\
        {}&=\e^{-(n-1)k}\sum_\nu\|f((\cdot)\cdot(0,\e^{k-T}))\|^{q_n}_{L^{q_n}(z_\nu\cV)}\label{eq:S4con3rdlasequ}\\
        {}&\lesssim\e^{-(n-1)k}\|f((\cdot)\cdot(0,\e^{k-T}))\|^{q_n}_{L^{q_n}(\bH^n)}\label{eq:S4conlasine}\\
        {}&=\e^{-(n-1)k+(n-1)(k-T)}\|f\|^{q_n}_{L^{q_n}(\bH^n)}=\e^{-(n-1)T}\|f\|^{q_n}_{L^{q_n}(\bH^n)},\notag
    \end{align}
    where the inequalities \eqref{eq:S4con1stine} and \eqref{eq:S4conlasine} follow from the finite overlap properties of $\{z_\nu\cU\}_\nu$ and $\{z_\nu\cV\}_\nu$ respectively, and the equalities \eqref{eq:S4con2ndequ} and \eqref{eq:S4con3rdlasequ} follow from the left-invariance of the Riemannian measure $\d V$. So the estimate in Proposition~\ref{prop:S4heilocmain} is proved for $f\in C^\infty_c(\bH^n)$, and can extend to all $f\in L^{q_n}(\bH^n)$ by density.
\end{proof}

\section{Proof of Theorem~\ref{thm:main}}\label{sec:5}

\begin{proof}[Proof of Theorem~\ref{thm:main}]
    By Theorems~\ref{thm:S3main} and~\ref{thm:S4main}, for $\Real\alpha>A_n(q_n)$,
    \begin{align}\label{eq:S5bouqn}
        \|\fm^\alpha(f)\|_{L^{q_n}(\bH^n)}\lesssim_\alpha\left(1+\sum_{T=10}^\infty T\,\e^{-\frac{n-1}{q_n}T}\right)\|f\|_{L^{q_n}(\bH^n)}\lesssim \|f\|_{L^{q_n}(\bH^n)}.
    \end{align}
    This proves Theorem~\ref{thm:main} at $p=q_n$.

    For the remaining $2<p<\infty$, we apply El Kohen's bounds \cite[Theorem~3, 2)]{ElK80spherical} on $L^2(\bH^n)$ for $\Real\alpha>1/2-(n-1)/2$ and on $L^\infty(\bH^n)$ for $\Real\alpha>0$. Interpolating between these bounds with \eqref{eq:S5bouqn} as in the proof of \cite[Theorem~1.2]{CSWY25spherical} completes the proof.
\end{proof}

\section*{}

\subsection*{Declaration of AI usage}

During the preparation of the manuscript, the author used GPT-6.2 Astra to assist with computations and language editing. The author takes responsibility for the mathematical arguments and the final content of the paper.

\subsection*{Acknowledgments}

The author was supported by the China Postdoctoral Science Foundation (No. 2026M804234).


\providecommand{\bysame}{\leavevmode\hbox to3em{\hrulefill}\thinspace}
\providecommand{\href}[2]{#2}

\end{document}